\documentclass{amsart}
\usepackage{color}
\usepackage{graphicx}
\usepackage{amsmath,amscd}
\usepackage{amssymb}
\input epsf
\usepackage{epsfig}
\usepackage{stmaryrd}

\usepackage{enumerate}
\newtheorem{theorem}{Theorem}[section]
\newtheorem{lemma}[theorem]{Lemma}

\newtheorem{proposition}[theorem]{Proposition}
\theoremstyle{definition}
\newtheorem{definition}[theorem]{Definition}

\theoremstyle{remark}
\newtheorem{remark}[theorem]{Remark}

\numberwithin{equation}{section}

\newcommand{\Real}{{\mathbb R}}

\newcommand{\eps}{\varepsilon}

\newcommand {\hide}[1]{}

\newcommand{\cp}{\text{cp}}

\begin{document}
\title[Betti numbers of sub-Pfaffian sets]
{Betti numbers of sub-Pfaffian sets\\ defined with a quantifier alternation}
\author{Mahana Mansfield}
\address{Mahana Mansfield\\
Independent researcher}
\email{mahanamansfield@gmail.com}
\author{Nicolai Vorobjov}
\address{Nicolai Vorobjov\\
St. Petersburg Department of Steklov Mathematical Institute}
\email{nicolaivorobjov@gmail.com}

\begin{abstract}
Let $X$ be a subset in $[-1,1]^{n_{0}} \subset \mathbb{R}^{n_{0}}$ defined by one of the expressions
$$
\{x_{0}|\> \exists x_1 \forall x_2((x_{0},x_{1},x_{2})\in X_2)\}\quad \text{or} \quad
\{x_{0}|\> \forall x_1 \exists x_2((x_{0},x_{1},x_{2})\in X_2)\},
$$
where $x_{i} \in [-1,1]^{n_{i}},\> 0 \le i \le 2$,
quantifiers are restricted to unit cubes, and
$X_2 \subset [-1,1]^{n_{0}+n_1+n_{2}}$
is a semi-Pfaffian set given by a Boolean combination of
equations and inequalities with Pfaffian functions defined in a bounded neighbourhood of $[-1,1]^{n_{0}+n_1+n_{2}}$.
We prove that if Pfaffian functions have common Pfaffian chain of order $\ell$, their degrees don't exceed $D$
and their number is $s$, then the sum of Betti numbers of $X$ is at most polynomial in
\begin{equation*}
2^{\ell^2 M^2} s^{M^2} (DM)^{\ell M^2},
\end{equation*}
where $M=n_0 n_1 n_2$.
\end{abstract}

\maketitle

\section{Introduction}

Let $X$ be a subset in $[-1,1]^{n_{0}} \subset \mathbb{R}^{n_{0}}$ defined by one of the expressions
\begin{equation}\label{arbSet}
\{x_{0}|\> \exists x_1 \forall x_2((x_{0},x_{1},x_{2})\in X_2)\}\quad \text{or} \quad
\{x_{0}|\> \forall x_1 \exists x_2((x_{0},x_{1},x_{2})\in X_2)\},
\end{equation}
where $x_{i} \in [-1,1]^{n_{i}},\> 0 \le i \le 2$,
quantifiers are restricted to unit cubes, and
$X_2 \subset [-1,1]^{n_{0}+n_1+n_{2}}$
is a semi-Pfaffian set given by a Boolean combination of
equations and inequalities with Pfaffian functions defined in a bounded neighbourhood of $[-1,1]^{n_{0}+n_1+n_{2}}$.
Our main aim is to prove a ``singly-exponential'' upper bound on Betti numbers
of $X$ in terms of complexity (numbers of variables, degrees, etc.) of the formula defining set $X_2$.

Estimating Betti numbers of algebraic sets is a classical problem originating, in modern form, in works
by Petrovskii, Oleinik, Milnor and Thom \cite{O, OP, M, T}.
The important property of upper bounds obtained in these papers is that they are ``singly exponential''
in the number of variables of polynomials involved (see Proposition~\ref{prop:semi}, for example).
Note, that currently known methods of cellular decompositions (in particular, triangulations) of semialgebraic sets
produce ``doubly exponential'' number of cells, implying upper bounds on homologies in which the number
of variables appears on the ``third floor'' of exponentiation.

The topic was developed further in several different directions.
Firstly, upper bounds where obtained for semialgebraic sets defined by {\em arbitrary} Boolean combinations
of polynomial equations and inequalities \cite{GV04, GV09}, which is a non-trivial generalisation.
Secondly, similar bounds were proved for {\em semi-Pfaffian sets}, defined by arbitrary Boolean combinations
of equations and inequalities with Pfaffian functions,
and for restricted sub-Pfaffian sets represented as  projections of semi-Pfaffian sets \cite{GV09}.
Thirdly, upper bounds were proved for sub-Pfaffian sets defined by formulas of the kind (\ref{arbSet})
but with arbitrary finite number of quantifier alternations, in which
quantifier-free semi-Pfaffian sets are either open or closed \cite{GVZ}.
In this paper we use all of these strands, and obtain bounds for sets defined by (\ref{arbSet}) with an
{\em arbitrary} semi-Pfaffian set $X_2 \subset [-1,1]^{n_0+n_1+n_2}$ (Theorem~\ref{th:two-block-complexity}).

The original version of this paper appeared as a part of the PhD thesis \cite{C} by the first author, written under
supervision of the second.
The proof of the bound in \cite{C} contained a gap which we fix in the present text.

\section{Technical tools}

In order to introduce technical tools and refer to the known results,
let us generalize the original setting.
Assume now that $X$ is a subset in $[-1,1]^{n_{0}} \subset \mathbb{R}^{n_{0}}$ defined by expression
\begin{equation}\label{eq:gener}
X = \{x_{0}|\> Q_{1}x_{1}Q_{2}x_{2}\ldots Q_{\nu}x_{\nu}((x_{0},x_{1},\ldots,x_{\nu})\in X_{\nu})\},
\end{equation}
where $Q_{i} \in \{\exists, \forall\}$, $Q_{i} \neq Q_{i+1}$, $x_{i} \in [-1,1]^{n_{i}}$,
quantifiers are restricted to unit cubes, and
$X_{\nu} \subset [-1,1]^{n_{0}+\hdots+n_{\nu}}$ is a set definable in an o-minimal structure over $\Real$.

This paper uses methods and ideas from two main sources.

In \cite{GVZ}, a method is presented for bounding the Betti numbers of a closed surjective cellular map using
a particular spectral sequence.
This is then used to demonstrate how to bound the Betti numbers of a set of the form \eqref{eq:gener}, in the case where
$X_{\nu}$ is either open or closed definable set in $[-1,1]^{n_0+ \cdots +n_\nu}$.
Firstly, suitable versions of the Alexander's duality, the Mayer-Vietoris inequality and De Morgan's law are formulated.
Then some forms of notation to manipulate various specific unions and intersections are introduced.
These tools are then used, along with the fact that the existential quantifier is
equivalent to projection, to transform the problem into a form that can be solved using the spectral sequence method
applied to the projection map.
Finally, upper bounds for sub-Pfaffian sets are found by simply counting the number of terms in the expression
resulting from the above, and directly calculating the complexity of the summand.

In \cite{GV09}, a method is introduced to approximate a given definable set by a 2-parametric definable family
of compact sets, based on definable families {\em representing} (in a certain formal sense) a given set.
The representation is axiomatically defined, and a particular case of such representation is
constructed for a bounded set of points satisfying a Boolean combination of equations and inequalities
with continuous definable functions.
This result is then used to deduce upper bounds on Betti numbers of sub-Pfaffian sets,
both in the quantifier-free case, and, making use of the spectral sequence result above, in the case of a single projection.

We seeks to combine the above ideas to produce a bound for any definable set given by \eqref{arbSet}
(a particular case of \eqref{eq:gener}),
in terms of homologies of a Boolean combination involving quantifier-free part $X_2$ of \eqref{arbSet}.

We now proceed by presenting various parts of the two aforementioned papers \cite{GV09, GVZ},
adapted and generalised to the new context.
All sets and maps in the remaining part of the paper are assumed to be definable in an o-minimal structure over the reals,
unless explicitly stated otherwise.

\subsection{O-minimal and sub-Pfaffian categories}

We will be working with sets and maps definable in an o-minimal structure over the reals.
All necessary information about o-minimality that we use, can be found in \cite{Coste} or \cite{vdD}. 

We will be particulary interested in a special case of o-minimal category, namely in restricted 
sub-Pfaffian sets and maps.
Definitions of these concepts together with the related numerical parameters, collectively known as {\em format},
as well as their basic properties can be found in the survey \cite{GV-nato}.
Foundations of the theory of Pfaffian functions are developed in \cite{Kh}.

\subsection{A spectral sequence associated with a projection map}

This section is taken directly from \cite{GVZ}.

\begin{definition} A continuous map $f:\> X \to Y$ is {\em locally split} if for any $y \in Y$
there is an open neighbourhood $U$ of $y$ and a section $s:\> U \to X$ of $f$ (that is, $s$
is continuous and $f \circ s= {\rm Id}$).
\end{definition}

\begin{lemma}\label{le:section}
Let $Z \subset X\times Y$ and let $f:\> X \times Y \to Y$ be a the coordinate projection map, $f(x,y)=y$.
For $x \in X$, denote $Z_x:= \{ y \in Y |\> (x,y) \in Z \}$.
If for every $x \in X$ the set $Z_x$ is open in $Y$, then $f|_Z$ is locally split.
\end{lemma}

\begin{proof}
Fix $y_0 \in f(Z)$.
Choose arbitrary $x_0$ such that $(x_0, y_0) \in Z$.
Then $Z_{x_0}$ is an open neighbourhood of $y_0$ in $Y$.
It follows, that the map $s:\> Z_{x_0} \to Z,\> y \mapsto (x_0,y)$ is a section of $f$.
\end{proof}

\begin{definition}\label{def:fibred}
For two maps $f_{1}: X_{1} \to Y$ and $f_{2}: X_{2} \to Y$, the \em fibred product \em of $X_{1}$
and $X_{2}$ is defined as
\begin{center}
$X_{1} \times_{Y} X_{2} = \{(x_{1}, x_{2}) \in X_{1} \times X_{2}: f_{1}(x_{1}) = f_{2}(x_{2})\}$.
\end{center}
\end{definition}

\begin{proposition}[Theorem~1, \cite{GVZ}]\label{spectralSeqSurjMap}
Let $X \subset [-1,1]^n$ be a definable set and $\pi:\> X \to Y$ be the projection map
from $X$ to its image $Y \subset [-1,1]^m$, $m \le n$.
Assume that $\pi$ is either closed or locally split.

Then for any Abelian group $\Gamma$,
there exists a spectral sequence $E_{p,q}^{r}$, with $p,q \ge 0$, converging to $H_{\ast}(Y,\Gamma)$ with
\begin{equation*}
E_{p,q}^{1} = H_{q}({\bf W}_{p},\Gamma)
\end{equation*}
where
\begin{equation*}
{\bf W}_{p} = \underbrace{X\times_{Y} \ldots \times_{Y} X}_{p+1\text{ times}}.
\end{equation*}
In particular,
\begin{equation*}
\dim H_{k}(Y,\Gamma) \leq \sum_{p+q = k} \dim H_{q}({\bf W}_{p},\Gamma),
\end{equation*}
for all $k$.
\end{proposition}

\begin{remark}
In \cite[Theorem~1]{GVZ}, sets $X, Y$ are assumed to be finite CW-complexes and the map $\pi$ a
surjective cellular map, either closed or locally split.
Since definable sets are triangulable, this immediately implies Proposition~\ref{spectralSeqSurjMap}.
\end{remark}

\subsection{Alexander's duality}\label{sec:alexander}

In this section we give an elementary proof of a version of Alexander's duality theorem for not necessarily open
or closed sets in o-minimal structures over $\Real$.
Removing the opennes or closeness requirement is not common in literature,
for the semialgebraic case see \cite[Corollary 5.9]{DK}.

Let
\begin{equation*}
I_{i}^{n} := \bigcap_{1 \leq j \leq n} \{-i \leq x_{j} \leq i\} \subset \mathbb{R}^{n}.
\end{equation*}

Define the ``thick boundary'' $\partial I_{i}^{n} = I_{i+1}^{n} \backslash I_{i}^{n}$.

\begin{lemma}[Alexander's duality]\label{Alexander2}
Let $n\geq 1$, $i\geq 1$, and let $X\subset I_i^n$ be definable
in an o-minimal structure over $\Real$.
Then, for every integer $q\leq n-1$,
\begin{equation}\label{eq:Alexander2}
 H_q(I_i^n\setminus X,\mathbb R) \cong \widetilde H_{n-q-1}(X\cup\partial I_i^n,\mathbb R).
\end{equation}
\end{lemma}

\begin{proof}
Let $0\leq q$.
Denote $D:=I_{i+1}^n$, and form a topological sphere $\Sigma=D_+\cup_{\partial D}D_-$ by gluing two copies of the closed
$n$-ball $D$ along their boundaries.
Regard $I_i^n$ as a subset
of the interior of $D_+$, and denote
$$
 E:=D_+\setminus I_i^n=\partial I_i^n, \qquad T:=X\cup E\subset\Sigma.
$$
Since $E$ contains the common boundary of the two copies of $D$,
there is a disjoint union
\begin{equation}\label{eq:Alexander2-complement}
 \Sigma\setminus T
 = (I_i^n\setminus X) \sqcup \operatorname{int}(D_-).
\end{equation}
The second summand is contractible.
Therefore, including in degree zero, the reduced homology of the left-hand side is the unreduced
homology of $I_i^n\setminus X$, i.e.,
\begin{equation}\label{eq:Alexander2-components}
 \widetilde H_q(\Sigma\setminus T,\mathbb R)
 \cong H_q(I_i^n\setminus X,\mathbb R)
 \quad(q\geq0).
\end{equation}

We next establish Alexander's duality for a not necessarily closed or open set $T$ contained in the sphere $\Sigma$. 
By the o-minimal triangulation theorem \cite[Theorem~2.9]{vdD}, there are a finite simplicial complex $K$
and a definable homeomorphism $h:|K|\to\Sigma$ such that $h^{-1}(T)$ is a union of relatively open simplices of $K$.
Identify $T$ with its inverse image under $h$.  
Let $K'$ be the barycentric subdivision of $K$.
Recall that the vertices of $K'$ are in one-to-one correspondence with the nonempty simplices of $K$, namely,
the vertex corresponding to $\sigma\in K$ is its barycenter $b_\sigma$.

Color $b_\sigma$ red if $\operatorname{relint}(\sigma)\subset T$, and blue otherwise.
Let $R$ and $B$ be the full subcomplexes of $K'$ spanned by the red and blue vertices, respectively.

To construct the relevant deformation retractions, take a simplex $[b_{\sigma_0},\ldots,b_{\sigma_r}]$ of $K'$, with
$\sigma_0 \subset \cdots \subset \sigma_r$, and write $z=\sum_{j=0}^r\lambda_j b_{\sigma_j}$,
where each $0 \le \lambda_j \le 1$ and $\sum_{j=0}^r \lambda_j =1$.
If $j_0=\max\{j:\lambda_j>0\}$, then
$z\in\operatorname{relint}(\sigma_{j_0})$.
Consequently, $z\in T$ if and only if $b_{\sigma_{j_0}}$ is red.
For $z\in T$, the sum $\lambda_R$ of the red barycentric coordinates is positive, and the linear homotopy
from $z$ to
$$
 r_R(z):=\lambda_R^{-1}
       \sum_{b_{\sigma_j}\text{ red}}\lambda_j b_{\sigma_j}
$$
stays in $T$ and fixes $R$ pointwise.
Thus $R$ is a strong deformation retract of $T$.

Similarly, wherever the sum $\lambda_B$ of the blue
coordinates is positive, define
$$
 r_B(z):=\lambda_B^{-1} \sum_{b_{\sigma_j}\text{ blue}}\lambda_j b_{\sigma_j}.
$$
The linear homotopy from $z$ to $r_B(z)$ is a strong deformation retraction both of $|K|\setminus T$ and
of $|K|\setminus R$ onto $B$. 
Indeed, for $z\notin T$ the largest index with positive coefficient is blue and remains so throughout the
homotopy, while for $z\notin R$ the total blue coefficient remains positive.
The constructions agree on common faces, so they define continuous homotopies on the indicated spaces.

Since $R$ is a finite subcomplex, classical Alexander duality applies to $R \subset \Sigma \cong S^n$. 
The retractions above give
$$
 \widetilde H_q(\Sigma\setminus T,\Real)
 \cong \widetilde H_q(\Sigma\setminus R,\Real)
 \cong \widetilde H^{n-q-1}(R,\Real)
 \cong \widetilde H^{n-q-1}(T,\Real).
$$
The homology groups of $T$ are finite-dimensional, since $T\simeq R$.
Over $\Real$, the universal coefficient theorem identifies cohomology with the dual of homology, and hence
$\widetilde H^{n-q-1}(T,\Real)$ is isomorphic to $\widetilde H_{n-q-1}(T,\Real)$.
Together with \eqref{eq:Alexander2-components}, this proves \eqref{eq:Alexander2} for $q \ge 0$.
For $q<0$ both sides vanish, the left-hand side by convention, and the right-hand side because $T$
is homotopy equivalent to a finite subcomplex lying in a proper closed $n$-ball in
$\Sigma$, thus its homology vanishes in degrees at least $n$.
\end{proof}

\subsection{Mayer-Vietoris inequality}

\begin{lemma}[Mayer-Vietoris inequality]\label{MVGen}
Let $X_{1}, \ldots, X_{m} \subset I_i^{n}$ be all open or all closed in $I_i^{n}$.  Then
\begin{equation*}
b_{q}\left( \bigcup_{1\leq j \leq m} X_{j} \right) \leq \sum_{\substack{J \subset
\{1, \ldots, m\}\\ |J| \le q+1}} b_{q - |J| + 1}
\left( \bigcap_{j \in J} X_{j} \right)
\end{equation*}
and
\begin{equation*}
b_{q}\left( \bigcap_{1\leq j \leq m} X_{j} \right) \leq \sum_{J \subset \{1, \ldots, m\}} b_{q + |J| - 1}
\left( \bigcup_{j \in J} X_{j} \right),
\end{equation*}
where $b_{q}$ is the $q$-th Betti number.
We assume, that $b_k=0$ for $k<0$.
\end{lemma}

\begin{proof}
This is a well-known corollary to the Mayer–Vietoris sequence.
\end{proof}

\subsection{Approximation of definable sets by compact families}\label{compSec}

We now describe a method to construct a compact set approximating an arbitrary set, which can
belong to a large class of definable sets, including sets defined by Boolean combinations of equations and inequalities
with continuous definable functions.

We take the next definition and two lemmas directly from \cite{GV09}:

\begin{definition}\label{representation}
Let $G$ be a definable compact set.  Consider a definable family $\{S_{\delta}\}_{\delta>0}$
of compact subsets of $G$ such that, for
all $\delta', \delta \in (0,1)$, if $\delta'>\delta$, then $S_{\delta'} \subset S_{\delta}$.
Denote $S:=\bigcup_{\delta>0}S_{\delta}$.

For each $\delta>0$, let $\{S_{\delta,\varepsilon}\}_{\delta,\varepsilon>0}$ be a definable family of compact subsets of $G$ such
that:
\begin{enumerate}[(i)]
\item for all $\varepsilon, \varepsilon' \in (0,1)$, if $\varepsilon' > \varepsilon$, then $S_{\delta,\varepsilon} \subset
    S_{\delta, \varepsilon'}$;
\item $S_{\delta} = \bigcap_{\varepsilon>0}S_{\delta, \varepsilon}$;
\item for all $\delta'>0$ sufficiently smaller than $\delta$, and for all $\varepsilon'>0$, there exists an open in $G$ set $U
    \subset G$ such that $S_{\delta} \subset U \subset S_{\delta', \varepsilon'}$.
\end{enumerate}
We say that $S$ is \em represented \em by the families $\{S_{\delta}\}_{\delta>0}$ and
$\{S_{\delta,\varepsilon}\}_{\delta,\varepsilon>0}$ in $G$, or equivalently, that
$\left(\{S_{\delta}\}_{\delta>0}, \{S_{\delta,\varepsilon}\}_{\delta,\varepsilon>0} \right)$
is a representation of $S$ in $G$.
\end{definition}

Let $S'$ be represented by $(\{S'_{\delta}\}_{\delta>0}, \{S'_{\delta,\varepsilon}\}_{\delta,\varepsilon>0})$
in $G$, and let $S''$ be represented by $(\{S''_{\delta}\}_{\delta>0},
\{S''_{\delta,\varepsilon}\}_{\delta,\varepsilon>0})$ in $G$.

\begin{lemma}\label{repJoinSets}
The set $S' \cap S''$ is represented by $(\{S'_{\delta}\cap S''_{\delta}\}_{\delta>0},
\{S'_{\delta,\varepsilon}\cap
S''_{\delta,\varepsilon}\}_{\delta,\varepsilon>0})$ in $G$,
while $S' \cup S''$ is represented by $(\{S'_{\delta}\cup
S''_{\delta}\}_{\delta>0}, \{S'_{\delta,\varepsilon}\cup S''_{\delta,\varepsilon}\}_{\delta,\varepsilon>0})$
in $G$.
\end{lemma}

\begin{proof}
By checking of Definition \ref{representation}.
\end{proof}

\begin{definition}
For an integer $i>0$, let
\begin{equation*}
I_{i}^{n} := \bigcap_{1 \leq j \leq n} \{-i \leq x_{j} \leq i\} \subset G.
\end{equation*}
Let $X \subset I_i^n$ be a definable set, $\pi:\> I_i^n \to I_i^m$, where $m \le n$, be
a projection map, and a horizontal line over a set in $I_i^k$ denote its complement in $I_i^k$.
The set ${\rm cp} (X):= \overline{\pi({\overline X})}$ is called co-projection of $X$ (in $I_i^m$).
\end{definition}

\begin{lemma}\label{openRep}
For definable $S \subset I_i^n$, represented by
$(\{S_{\delta}\}_{\delta>0}, \{S_{\delta, \varepsilon}\}_{\delta, \varepsilon>0})$,
the projection $\pi (S)$ is represented by
$(\{\pi(S_{\delta})\}_{\delta>0}, \{\pi(S_{\delta, \varepsilon})\}_{\delta, \varepsilon>0})$.
\end{lemma}

\begin{proof}
Follows from checking Definition \ref{representation}.
\end{proof}

Lemma~\ref{openRep} implies that if a definable set $S \subset I_i^n$ is represented by
$$\left(\{S_{\delta}\}_{\delta>0}, \{S_{\delta,\varepsilon}\}_{\delta,\varepsilon>0} \right),$$
then $\pi(S)$ is represented by
$(\{\pi(S_{\delta})\}_{\delta>0}, \{\pi(S_{\delta, \varepsilon})\}_{\delta, \varepsilon>0})$.

\begin{lemma}\label{subsets}
For $X,Y \subset I_i^n$,
if $X \subset Y$, then ${\rm cp}(X) \subset {\rm cp}(Y)$.
\end{lemma}

\begin{proof}
We have $X \subset Y$, therefore $\overline{X} \supset \overline{Y}$,
$\pi(\overline{X}) \supset \pi(\overline{Y})$, and
$\overline{\pi(\overline{X})} \subset \overline{\pi(\overline{Y})}$.
\end{proof}

Since $S_\delta$ and $S_{\delta, \eps}$ are compact sets, so are ${\rm cp} (S_\delta)$ and
${\rm cp} (S_{\delta, \eps})$.

We now describe a method of constructing representing families
$\{S'_\delta\},\ \{S'_{\delta, \eps}\}$
for ${\rm cp}(S)$ in the case when $G=[-1,1]^n$ and
the set $S$ is defined by a Boolean combination of equations and strict inequalities with Pfaffian functions
defined in a bounded neighbourhood of $[-1,1]^n$.

Let $G=H \times I^\ell$, where $H :=I^m$, where coordinales are $(x,y) \in H \times I^\ell$.
Then
$$
{\rm cp}(S)= \overline{ \pi_x ( \overline{S})}= \left\{x \in H |\ \forall y \in I^\ell\ ((x,y) \in S \right\},
$$
where $\pi_x:\> G \to H$ is the projection map.
Introduce another copy $H_v=I^m$ of the space $H$ with coordinates $v \in H_v$.
In what follows we will drop the subscript $v$ in $H_v$ and will be writing, for example, $(x,v) \in H \times H$.

Let $E:= \overline{S}=G \setminus S$ and represent $E$ by a Boolean combination (without negations) $\Phi$
of equations $f=0$ and inequalities $g>0$.
For every $0 \le t \le 1$ define $E_t \subset G$ by a Boolean formula $\Phi_t$ obtained from $\Phi$
replacing each inequality $g>0$ by $g \ge t$.
Note, that each $E_t$ is compact and $\bigcup_{0<t \le 1} E_t=E$.

Fix $N \in {\mathbb N}$, to be specified later.
Define the following sets.
\begin{equation}\label{eq:W}
W_{\delta, \eps}:=  \left\{ (x,v,y,t)|\> 0 <t \le 1, (v,y) \in E_t,
\| x-v \|^2+ \eps^2 <\delta^2 t^{2N} \right\},
\end{equation}
$$
S'_{\delta, \eps}:= \overline{\pi_x(W_{\delta, \eps})}, \quad S'_\delta:= S'_{\delta, 0}.
$$

\begin{lemma}\label{le:compact}
Sets $S'_{\delta, \eps}$ and $S'_\delta$ are compact for every $\delta>0, \eps>0$.
\end{lemma}

\begin{proof}
For a fixed triple $(v,y,t)$, inequalities $\| x-v \|^2+ \eps^2 <\delta^2 t^{2N}$,
$\| x-v \|^2<\delta^2 t^{2N}$ define, for all $\delta, \eps$, open balls in $H$, possibly empty.
Therefore, $\pi_x(W_{\delta, \eps})$, $\pi_x(W_{\delta, 0})$ are a (generally infinite) unions of open sets in $H$, hence open.
It follows that their complements $S'_{\delta, \eps},\ S'_{\delta, 0}$ are compact. 
\end{proof}

\begin{lemma}\label{le:equality}
${\rm cp} (S)= \bigcup_{\delta} S'_\delta$.
\end{lemma}

\begin{proof}
Proving separately two inclusions.

First prove that for every $\delta$, $S'_\delta \subset {\rm cp}(S)$.
Suppose that $x' \not\in {\rm cp}(S)$.
It follows that $x' \in \pi_x(E)$, i.e., there exists $y'$ such that $(x',y') \in E$.
Since $E= \bigcup_t E_t$, there exists $t$ such that $(x',y') \in E_t$.
Choose $v'=x'$, then $\| x'-v'\|^2=0< \delta^2t^{2N}$.
Hence, $(x',v',y',t) \in W_{\delta, 0}$, implying $x' \in \pi_x(W_{\delta, 0})$.
Therefore, $x' \not\in \overline{\pi_x(W_{\delta,0})} = S'_\delta$, which proves
the inclusion in one direction.

Now we prove that ${\rm cp}(S) \subset \bigcup_\delta S'_\delta$.

Let $x' \in {\rm cp}(S)$.
For every $1 \le i \le s$ define $V:= \{(v,y,t) \in G \times [0,1]|\> (v,y) \in E_t \}$
(here $E_0$ is defined as $E$ with $>$ replaced by $\ge$).
Note, that $V$ is compact, and, by our supposition on the domain of Pfaffian functions under
consideration, is globally subanalytic.

On $V$ define two functions, $F_{x'}(v,y,t)= \|x'-v \|$ and $T(v,y,t)=t$.

Notice that
\begin{equation}\label{eq:loja}
\{ F_{x'}=0 \} \subset \{T=0 \}.
\end{equation}
Indeed, if $F_{x'}(v,y,t)= 0$, then $x'=v$.
Under supposition that $t>0$, we would have $(x',y) \in E$, since $(v,y) \in E_{t} \subset E$,
which contradicts $x' \in {\rm cp}(S)$. It follows that $t=0$.

By a subanalytic version of {\L}ojasiewicz inequality \cite[Theorem~2.20]{BM}, the inclusion (\ref{eq:loja})
implies that there exist constants $C_{x'}>1$ and $N \in {\mathbb N}$ such that
$$
t^{N} \le C_{x'} \|x'-v \|
$$
for every $(v,y,t) \in V=\{(v,y,t) \in G \times [0,1]|\> (v,y) \in E_t \}$.
(Note, that, by \cite{BM}, the constant $N$ is independent of $x'$).

Choosing $\delta_{x'}$ such that $0< \delta_{x'} < 1/C_{x'}$, we get $\delta_{x'}t^N \le \| x'-v \|$.
By definition of $S'_{\delta_x'}$, this implies $x' \in S'_{\delta_x'}$, hence $x' \in \bigcup_{0<\delta <1} S'_\delta$. 
\end{proof}

\begin{lemma}\label{le:rep-cp}
Families $\{S'_\delta \}_{\delta>0},\> \{ S'_{\delta, \eps}\}_{\delta>0, \eps >0}$ represent ${\rm cp}(S)$.
\end{lemma}

\begin{proof}
In view of Lemmas~\ref{le:compact} and \ref{le:equality}, it remains to check properties (i)--(iii) in
Definition~\ref{representation}.
Property (i) is obvious.
Property (ii) follows from the fact that inequalities $\|x-v \|^2+ \eps^2 < \delta^2t^{2N}$ hold for
all sufficiently small $\eps >0$ iff $\|x-v \|^2< \delta^2t^{2N}$.

We now prove (iii).
Let constants $\delta,\ \delta'$ and $\eps'$ be as in (iii), i.e., $0< \delta' < \delta$ and $0 < \eps'$.
Define
$$
\eta:= \frac{(\delta- \delta') \eps'}{2 \delta'} >0.
$$
We claim that for any $x' \in S'_\delta$ and any $x'' \in H$ such that $\|x'-x'' \| < \eta$ we have
$x'' \in S'_{\delta', \eps'}$.
It then follows that a neighbourhood of $S'_\delta$ in $H$ is contained in $S'_{\delta', \eps'}$.
Indeed, since $x' \in S'_\delta$ we have $\| x'-v \| \ge \delta t^N$.
Then, by the triangle inequality,
\begin{equation}\label{eq:triangle}
\| x''-v \| \ge \|x'-v \|- \|x'-x'' \| > \delta t^N- \eta.
\end{equation}

If $\eps' \ge \delta' t^N$, then $\|x'' -v\|^2+ \eps'^2 \ge \delta'^2t^{2N}$, hence $x'' \in S'_{\delta', \eps'}$.

Now suppose that, conversely, $\delta' t^N > \eps'$.
A straightforward computation with this inequality and the formula for $\eta$ gives $\delta t^N - \eta > \delta' t^N$.
Then (\ref{eq:triangle}) implies $\| x''-v \|^2 + \eps'^2 > \delta'^2t^{2N}$,
hence again $x'' \in S'_{\delta', \eps'}$.
\end{proof}

We now return to the more general case, when $S$ is a set definable in an o-minimal structure over $\Real$.
The following definitions and lemma are taken  from
\cite{GV09}, with a slight modification of notation to indicate that $T$ depends on the family chosen to represent
$S$, and on the value $m$ (as defined below).

\begin{definition}\label{def:telescope}
For a sequence $\varepsilon_{0}, \delta_{0}, \varepsilon_{1}, \delta_{1}, \ldots, \varepsilon_{m}, \delta_{m}$,
where $m\geq0$, and a particular representation
$\Upsilon = (\{S_\delta \}_\delta, \{S_{\delta,\varepsilon}\}_{\delta, \varepsilon >0})$
of $S$, introduce the compact set
\begin{equation*}
T_{\Upsilon,m}(S):=S_{\delta_{0},\varepsilon_{0}} \cup S_{\delta_{1},\varepsilon_{1}} \cup \ldots \cup
S_{\delta_{m},\varepsilon_{m}}.
\end{equation*}
\end{definition}

\begin{definition}
Let ${\mathcal P}:={\mathcal P}(\eps_0, \ldots, \eps_\ell)$ be a predicate (property) over $(0,1)^{\ell +1}$.
We say that the property $\mathcal P$ holds for $0< \eps_0 \ll \eps_1 \ll \cdots \ll \eps_\ell \ll 1$
if there exist definable functions $f_k:\> (0,1)^{\ell -k} \to (0,1)$, where $k=0, \ldots ,\ell$
(with $f_\ell$ being a positive constant), such that $\mathcal P$ holds for any sequence $\eps_0, \ldots ,\eps_\ell$
satisfying
$$0< \eps_k < f_k(\eps_{k+1}, \ldots, \eps_\ell)$$
for $k=0, \ldots ,\ell$.
\end{definition}

\begin{lemma}\label{existC}
For any $m\geq 0$,  for
\begin{equation}\label{infintesimals}
0 < \varepsilon_{0} \ll \delta_{0} \ll \varepsilon_{1} \ll \delta_{1} \ll \ldots \ll \varepsilon_{m} \ll \delta_{m} \ll 1
\end{equation}
and for a representation $\Upsilon$ of $S$, there is a surjective map $C: \mathbf{T} \to \mathbf{S}$
from the finite set $\mathbf{T}$ of all connected components of $T_{\Upsilon,m}(S)$ onto the set $\mathbf{S}$
of all the connected components of $S$ such that, for
any $S' \in \mathbf{S}$, we have
\begin{equation*}
\bigcup_{T'\in C^{-1}(S')}T'=T_{\Upsilon,m}(S').
\end{equation*}
If $m>0$, then $C$ is bijective.
\end{lemma}

\begin{proof}
The surjectivity follows directly from Definition \ref{representation}.  Bijectivity is proven in Lemma 1.4 of
\cite{GV09}.
\end{proof}

The previous lemma essentially states that the passage to $T_{\Upsilon,m}$ preserves connectivity.
The next theorem is essentially the key result in \cite{GV09}, and is again taken directly from that text.

In what follows, we denote $T:=T_{\Upsilon,m}(S)$ whenever this does not lead to confusion.

Choose $m>0$, and assume that $S$ is connected in order to make the homotopy groups
$\pi_{k}(S)$ and $\pi_{k}(T)$ independent of a base
point.

\begin{proposition}[Theorem 1.5 \cite{GV09}]\label{STiso}
For a given representation $\Upsilon$ of $S$:
\begin{enumerate}[(i)]
\item For \eqref{infintesimals} and for every $1 \leq k \leq m$, there are epimorphisms
\begin{align*}
\psi_{k}&:\pi_{k}(T) \to \pi_{k}(S),\\
\phi_{k}&:H_{k}(T) \to H_{k}(S),
\end{align*}
and, in particular, ${\rm rank }\ H_{k}(S) \leq {\rm rank}\ H_{k}(T)$.

\item Let $G=[-1,1]^n$ and
the set $S$ be defined by a Boolean combination of equations and strict inequalities with Pfaffian functions
defined in a bounded neighbourhood of $[-1,1]^n$.
For \eqref{infintesimals} and for every $1 \leq k \leq m-1$, epimorphisms
$\psi_{k}$ and $\phi_{k}$ are isomorphisms. 
In particular, ${\rm rank}\ H_{k}(S) = {\rm rank}\ H_{k}(T)$.
Moreover, if $m\geq \dim(S)$, then $T\simeq S$.
\end{enumerate}
\end{proposition}

Lemma~\ref{existC} implies that for not necessarily connected $S$, we have
${\rm rank}\ H_{0}(S) = {\rm rank}\ H_{0}(T)$.

\section{Existing bounds}
\begin{definition}
Let $f, g, h:\mathbb{N}^{\ell} \to \mathbb{N}$ be three functions.
The expression $f \le O(g)^n$ means that that there  exists $c \in \mathbb{N}$ such that $f \le (cg)^n$ everywhere
on $\mathbb{N}^{\ell}$.
The expression $f \leq g^{O(h)}$ means that there exists $c \in \mathbb{N}$ such that $f \leq g^{ch}$ everywhere on $\mathbb{N}^{\ell}$.
\end{definition}

\begin{proposition}[\cite{GV09}, Theorem~6.3]\label{prop:semi}
Let $X \subset \Real^n$ be a semialgebraic set defined by a Boolean combination of equations and
inequalities with $s$ polynomials of degrees at most $d$.
Let $\nu:= \min \{k+1, n-k,s \}$.
Then the $k$-th Betti number satisfies $b_k(X) \le O(\nu sd)^n$.
\end{proposition}

\begin{proposition}[\cite{GV09}, Theorem~6.6]\label{prop:pfaff}
Let $X \subset (0,1)^n$  be a semi-Pfaffian set, defined by a Boolean combination of
equations and inequalities with s different Pfaffian functions.
Assume that all functions are defined in $(0,1)^n$, have a common Pfaffian chain of order $\ell$,
and have degree $(\alpha, \beta)$.
Let $\nu:= \min \{k+1, n-k,s \}$.
Then the $k$-th Betti number satisfies
$$b_k(X) \le (\nu s)^n 2^{\ell(\ell-1)/2} O(n \beta+ \min \{n, \ell \} \alpha)^{n+ \ell}.$$
\end{proposition}

\begin{proposition}[\cite{GV09}, Theorem~6.8]\label{prop:sub-pfaff}
Let $X \subset (0,1)^{n+m}$  be a semi-Pfaffian set, defined by a Boolean combination of
equations and inequalities with s different Pfaffian functions.
Assume that all functions are defined in $(0,1)^n$, have a common Pfaffian chain of order $\ell$,
and have degree $(\alpha, \beta)$.
Let $\pi:\> (0,1)^{n+m} \to (0,1)^n$ be the projection map.
Then
$$b_k(\pi (X)) \le (ks)^{O(n+(k+1)m)} 2^{O(k \ell)^2} ((n+(k+1)m)(\alpha + \beta))^{n +(k+1)m+k \ell}.$$
\end{proposition}

\section{Notations}

We now define an ``intersection'' of particular types of sets, again taking all definitions and lemmas
in this section directly from
\cite{GVZ}.

Let $p_{1}, \ldots, p_{i}$ be some positive integers to be defined later.

\begin{definition} \label{prodsOfSets}
\begin{itemize}

\item[(i)] Let $Y \subset I_{v}^{n_{0}} \times I_{v}^{(p_{1}+1)n_{1}} \times I_{v-1}^{(p_{2}+1)n_{2}} \times \ldots \times I_{\nu
    - l +2}^{(p_{l-1}+1)n_{l-1}} \times I_{1}^{n_{l} + \ldots + n_{i}}$, where $1 \leq l \leq i$, $v \geq i$, and let $J \subset
    \{(j_{l}, \ldots, j_{i}): 1 \leq j_{k} \leq p_{k} + 1, l \leq k \leq i\}$.  Then define $\bigsqcap_{i,J}^{l}Y$ as an intersection
    of sets
    \begin{multline*}
    \{(x_{0}, x_{1}^{(1)}, \ldots, x_{1}^{(p_{1}+1)}, \ldots, x_{i}^{(1)},\ldots, x_{i}^{(p_{i}+1)}): \\
    x_{0} \in I_{v}^{n_{0}}, x_{k}^{(m)} \in I_{v-k+1}^{n_{k}} (1 \leq k \leq l-1),    \\
    x_{k}^{(m)} \in I_{1}^{n_{k}} (l \leq k \leq i), (x_{0}, x_{1}^{(1)}, \ldots, x_{l-1}^{(p_{l-1}+1)}, x_{l}^{(j_{l})}, \ldots,
    x_{i}^{(j_{i})}) \in Y \}
    \end{multline*}
    over all $(j_{l},\ldots, j_{i}) \in J$.

\item[(ii)]  Let $Y \subset I_{v}^{n_{0}} \times I_{v}^{(p_{1}+1)n_{1}} \times I_{v-1}^{(p_{2}+1)n_{2}} \times \ldots \times
    I_{\nu - l +2}^{(p_{l-1}+1)n_{l-1}} \times I_{1}^{n_{l} + \ldots + n_{i}+ n_{i+1}}$.  Define $\bigsqcap_{i,J}^{l,i+1}Y$ as an
    intersection of sets
    \begin{multline*}
    \{(x_{0}, x_{1}^{(1)}, \ldots, x_{1}^{(p_{1}+1)}, \ldots, x_{i}^{(1)},\ldots, x_{i}^{(p_{i}+1)}, x_{i+1}): \\
    x_{0} \in I_{v}^{n_{0}}, x_{k}^{(m)} \in I_{v-k+1}^{n_{k}} (1 \leq k \leq l-1),  x_{k}^{(m)} \in I_{1}^{n_{k}} (l \leq k \leq
    i),  \\
     x_{i+1} \in I_{1}^{n_{i+1}}, (x_{0}, x_{1}^{(1)}, \ldots, x_{l-1}^{(p_{l-1}+1)}, x_{l}^{(j_{l})}, \ldots,
     x_{i}^{(j_{i})}, x_{i+1}) \in Y \}
    \end{multline*}
    over all $(j_{l},\ldots, j_{i}) \in J$.

\item[(iii)] If $l=i$ and $J = \{j: 1 \leq j \leq p_{i}+1\}$ we use the notation $\bigsqcap_{i}^{i}Y$ for $\bigsqcap_{i,J}^{i}Y$

\end{itemize}
\end{definition}

The following shows how these intersections combine:

\begin{lemma} \label{combProd}
Let
\begin{equation*}
Y \subset I_{v}^{n_{0}} \times I_{v}^{(p_{1}+1)n_{1}} \times I_{v-1}^{(p_{2}+1)n_{2}} \times \hdots \times
I_{v-l+2}^{(p_{l-1}+1)n_{l-1}} \times I_{1}^{n_{l}+\hdots + n_{i} + n_{i+1}}.
\end{equation*}
Then for any $J \subset \{j:1\leq j \leq  p_{i+1} + 1\}$, $J' \subset \{(j_{l}, \ldots, j_{i}): 1 \leq j_{k} \leq p_{k} +1, l \leq k
\leq i\}$ we have
\begin{equation*}
\bigsqcap_{i+1,J}^{i+1} \bigsqcap_{i,J'}^{l, i+1}Y = \bigsqcap_{i+1, J' \times J}^{l}Y.
\end{equation*}
\end{lemma}

\begin{proof}
Straightforward.
\end{proof}

We similarly define unions:

\begin{definition}
Let $Y$, $l$, $i$, $J$ be as in Definition \ref{prodsOfSets}.
Define $\bigsqcup_{i,J}^{l}Y$ and $\bigsqcup_{i,J}^{l,i+1}Y$ similar
to $\bigsqcap_{i,J}^{l}Y$ and $\bigsqcap_{i,J}^{l,i+1}Y$ respectively, replacing in Definition \ref{prodsOfSets}
intersections by unions.
\end{definition}

We now state a version of De Morgan's law, which show how symbols $\bigsqcap$, $\bigsqcup$
and the complement operation interact.

\begin{lemma}[De Morgan's Law]\label{DeMorgan}
We have
\begin{equation*}
\bigsqcup_{i,J}^{l}Y = \overline{\left(\bigsqcap_{i,J}^{l}\overline{Y}\right)}
\quad \text{and}\quad
\bigsqcup_{i,J}^{l,i+1}Y = \overline{\left(\bigsqcap_{i,J}^{l,i+1}\overline{Y}\right)},
\end{equation*}
where complements are taken with respect to appropriate cubes $I^k$.
\end{lemma}

\begin{proof}
Straightforward.
\end{proof}

We now define projections:

\begin{definition}\label{tiAndProj}
Let $t_{i} = n_{0} + n_{1}(p_{1}+1) + \hdots + n_{i}(p_{i}+1)$.
Define projection maps
\begin{equation*}
\pi_{i}:\mathbb{R}^{n_{0} + \hdots + n_{i}} \to \mathbb{R}^{n_{0} + \hdots + n_{i-1}}
\end{equation*}
\begin{equation*}
(x_{0}, \ldots, x_{i}) \mapsto (x_{0}, \ldots, x_{i-1})
\end{equation*}
and for $j<i$,
\begin{equation*}
\pi_{i,j}:\mathbb{R}^{t_{j}+n_{j+1}+\ldots+n_{i}} \to \mathbb{R}^{t_{j}+n_{j+1}+\ldots+n_{i-1}}
\end{equation*}
\begin{equation*}
(x_{0}, x_{1}^{(1)},\ldots,x_{j}^{(p_{j}+1)},x_{j+1},\ldots,x_{i}) \mapsto (x_{0},
x_{1}^{(1)},\ldots,x_{j}^{(p_{j}+1)},x_{j+1},\ldots,x_{i-1}).
\end{equation*}
\end{definition}

We finally state that unions and projections commute.

\begin{lemma} \label{unionProj}
Let
\begin{equation*}
Y \subset I_{v}^{n_{0}} \times I_{v}^{(p_{1}+1)n_{1}} \times I_{v-1}^{(p_{2}+1)n_{2}} \times \hdots \times
I_{v-l+2}^{(p_{l-1}+1)n_{l-1}} \times I_{1}^{n_{l}+\hdots + n_{i} + n_{i+1}}.
\end{equation*}
Then
\begin{equation*}
\bigsqcup_{i,J}^{l} \pi_{i+1,l-1}(Y) = \pi_{i+1,i}\left(\bigsqcup_{i,J}^{l,i+1}Y\right).
\end{equation*}
\end{lemma}

\begin{proof}
Straightforward.
\end{proof}

Generalizing notation from Section~\ref{sec:alexander}, define
for a set $I_{i}^{m_{i}} \times I_{i-1}^{m_{i-1}} \times \ldots \times I_{1}^{m_{1}}$, the ``thick boundary''
$\partial(I_{i}^{m_{i}} \times I_{i-1}^{m_{i-1}} \times \ldots \times I_{1}^{m_{1}})$ as
\begin{equation*}
(I_{i+1}^{m_{i}} \times I_{i}^{m_{i-1}} \times \ldots \times I_{2}^{m_{1}}) \backslash (I_{i}^{m_{i}} \times I_{i-1}^{m_{i-1}} \times
\ldots \times I_{1}^{m_{1}})
\end{equation*}
for even $i$, and as the closure of this difference for odd $i$.

Define
\begin{equation*}
B_{i}^{i} := \partial(I_{i-1}^{n_{0}+(p_{1}+1)n_{1}} \times I_{i-2}^{(p_{2}+1)n_{2}} \times \ldots \times I_{1}^{(p_{i-1}+1)n_{i-1}})
\times I_{1}^{n_{i}}.
\end{equation*}
For any $j$, $i < j$, define $B_{j}^{i} := \overline{B_{j-1}^{i}} \times I_{1}^{n_{j}}$,
where complements are in appropriate cubes.

\section{Corollary to Proposition~\ref{spectralSeqSurjMap}}

Using notations from previous section we get a corollary to Proposition~\ref{spectralSeqSurjMap} for projections.

Let again,  $p_{1}, \ldots, p_{i}$ be some positive integers to be defined later.

\begin{lemma} \label{specSeqAppli}
For any $v \ge i-1$, let
$$
Z \subset I_{v}^{n_{0}} \times I_{v}^{(p_{1}+1)n_{1}}
\times I_{v-1}^{(p_{2}+1)n_{2}} \times \hdots \times
I_{v-i+2}^{(p_{i-1}+1)n_{i-1}} \times I_{1}^{n_{i}}.
$$
Assume that the projection map $\pi_{i,i-1}$ is locally split.
Then
\begin{equation*}
b_{k}(\pi_{i,i-1}(Z)) \leq \sum_{p_{i}+q_{i} = k} b_{q_{i}} \left(\bigsqcap_{i}^{i}Z \right).
\end{equation*}
\end{lemma}

\begin{proof}
Proposition~\ref{spectralSeqSurjMap} implies for the surjective projection map $\pi :\> X \to Y$,
which is either closed or locally split, the inequality
\begin{equation*}
b_{k}(Y) \leq \sum_{p+q=k}b_{q}({\bf W}_{p}),
\end{equation*}
where
\begin{equation*}
{\bf W}_{p} = \underbrace{X\times_{Y} \ldots \times_{Y} X}_{p+1\text{ times}}.
\end{equation*}

Denoting
$$
I := I_{v}^{n_{0}} \times I_{v}^{(p_{1}+1)n_{1}} \times
I_{v-1}^{(p_{2}+1)n_{2}} \times \hdots \times
I_{v-i+2}^{(p_{i-1}+1)n_{i-1}},
$$
we have $Z \subset I \times I_{1}^{n_{i}}$, thus $\pi_{i,i-1}(Z) \subset I$.

From the definition of fibred product (see Definition~\ref{def:fibred}),
\begin{equation*}
{\bf W}_{p_{i}} =\{(a, b^{(1)}, b^{(2)},\ldots,b^{(p_{i}+1)}):a \in I, b^{(j)} \in I_{1}^{n_{i}},
(a,b^{(j)}) \in Z, 1 \leq j \leq p_{i}+1\},
\end{equation*}
which coincides with $\bigsqcap_{i}^{i}Z$.
\end{proof}

\section{Few blocks of quantifiers}

\subsection{One block of existential quantifiers}

In this case, $X = \{x_0: \exists x_1 ((x_0,x_1)\in X_1)\}$.

Take $m \ge \max \{ 1,q_0 \}$ and choose $0< \eps_0 \ll \delta_0 \ll \cdots \ll \eps_m \ll \delta_m$.

\begin{lemma}\label{oneQuantT}
For representation $\Upsilon=\Upsilon (X_1)$ of $X_{1}$,
\begin{equation*}
b_{q_{0}}(X) \leq \sum_{p_{1}+q_{1}=q_{0}} b_{q_{1}}\left(\bigsqcap_{1,J}^{1} T_{\Upsilon}(X_{1})\right),
\end{equation*}
where $J=\{1,\ldots,p_{1}+1\}$.
\end{lemma}

\begin{proof}
We have
\begin{align*}
b_{q_{0}}(X) &= b_{q_{0}}(\pi_{1}(X_{1})).
\end{align*}

Denote the representation of $\pi_{1}(X_{1})$, obtained from the representation $\Upsilon$ of $X_1$
using Lemma~\ref{openRep}, by $\Pi$.
Then, from Proposition~\ref{STiso}, the previous expression is bounded from above by
\begin{equation*}
 b_{q_{0}}(T_{\Pi}(\pi_{1}(X_{1}))),
\end{equation*}
which, by Lemma~\ref{openRep} and Definition~\ref{def:telescope}, is equal to
\begin{equation*}
 b_{q_{0}}(\pi_{1}(T_{\Upsilon}(X_{1}))),
\end{equation*}
and by Lemma~\ref{specSeqAppli} this is bounded by
\begin{equation*}
\sum_{p_{1}+q_{1} = q_{0}} b_{q_{1}}\left(\bigsqcap_{1}^{1}(T_{\Upsilon}(X_{1}))\right).
\end{equation*}
\end{proof}

Lemma~\ref{existC} implies the bound for $q_0=0$.

\begin{remark}
A straightforward calculation shows that Lemma~\ref{oneQuantT} and
Proposition~\ref{prop:pfaff} imply Proposition~\ref{prop:sub-pfaff}.
\end{remark}

\subsection{One block of universal quantifiers}
In this case,
$$X = \{x_0: \forall x_1 ((x_0,x_1)\in X_1)\},$$
where $X_1 \subset \Real^{n_0+n_1}$.

\begin{remark}
A suitable upper bound on $b_{q_{0}}(X)$, via the format of $X$, can be easily obtained
from the corresponding bound in the previous section, using Alexander's duality (Lemma~\ref{Alexander2}).
However we will prove the bound using another method, in order to demonstrate the technique, required further
for blocks of two quantifiers.
\end{remark}

Define $h_1:=n_0+n_1+1$.
Accordingly, define $\pi_1: \Real^{n_0+h_1} \to \Real^{n_0}$ and
${\rm cp}_1(X_{1})= \overline{\pi_1(\overline{X_1})}$.

In the next lemma $W_{\delta, \eps}$ relates to $X_1$ as in (\ref{eq:W}) the set $W_{\delta, \eps}$ relates to $S$.

\begin{lemma}\label{le:one-forall}
\begin{align*}
b_{q_{0}}(X) =& b_{q_{0}}(\overline{\pi_{1}(\overline{(X_{1})})}) \\
 \leq& \sum_{K\subset \{0,1, \ldots, m\}}\quad \sum_{p_{1}+q_{1}=n_{0}-q_{0}-2+|K|}b_{q_{1}}\left(
 \bigsqcap_{1,J}^{1}\left(\bigcup_{j \in K}W_{\delta_{j}, \varepsilon_{j}} \cup \partial I_{1}^{n_{0}} \times I^{h_{1}}_{1}\right),\right)
 \end{align*}
where $J=\{1,\ldots,p_{1}+1\}$.
\end{lemma}

\begin{proof}
Let $\Upsilon$ be the representation $\{({\rm cp}_1(X_{1}) )_{\delta, \varepsilon})\}_{\delta, \varepsilon>0}$
of ${\rm cp}_1(X_{1})$ (see Lemma~\ref{le:rep-cp}).
By Proposition~\ref{STiso}, $b_{q_{0}}({\rm cp}_1(X_{1})) \leq b_{q_{0}}(T_{\Upsilon}(\text{cp}(X_{1})))$,
and explicitly using the definition of $T_\Upsilon$ we have
\begin{align*}
\displaystyle
b_{q_{0}}\left(T_{\Upsilon}\left({\rm cp}_1 \left(X_{1}\right)\right)\right)&= b_{q_{0}}
\left(\left({\rm cp}_1(X_{1})\right)_{\delta_{0},
\varepsilon_{0}}  \cup \hdots \cup \left({\rm cp}_1(X_{1})\right)_{\delta_{m},
\varepsilon_{m}} \right)\\
&= b_{q_{0}}\left(\overline{\pi_1\left(W_{\delta_{0}, \varepsilon_{0}}\right)} \cup \hdots \cup
\overline{\pi_1\left(W_{\delta_{m}, \varepsilon_{m}}\right)}\right)\\
&= b_{q_{0}}\left(\overline{\pi_1\left(W_{\delta_{0}, \varepsilon_{0}}\right) \cap \hdots \cap
\pi_1\left(W_{\delta_{m}, \varepsilon_{m}}\right)}\right).
\end{align*}
Since $\pi_1(W_{\delta_i, \varepsilon_i})$ is open for each $i$, the set in the last line is closed.
By Lemma~\ref{Alexander2} (Alexander's duality) we have,
\begin{align*}
\displaystyle
&= b_{q_{0}}\left(\overline{\pi_1\left(W_{\delta_{0}, \varepsilon_{0}}\right) \cap \hdots \cap
\pi_1\left(W_{\delta_{m}, \varepsilon_{m}}\right)}\right) \\
&\le b_{n_{0}-q_{0}-1}\left(\left(\pi_1\left(W_{\delta_{0}, \varepsilon_{0}}\right) \cap \hdots \cap
\pi_1\left(W_{\delta_{m}, \varepsilon_{m}}\right) \right)\cup \partial I_{1}^{n_{0}}\right),
\end{align*}
and using Lemma~\ref{MVGen} (Mayer-Vietoris inequalities) this does not exceed
\begin{align*}
\displaystyle
&\sum_{K\subset \{0,1, \ldots, m\}} b_{n_{0}-q_{0}-2+|K|}\left(\bigcup_{j \in K}\pi_1\left(W_{\delta_{j},
\varepsilon_{j}}\right) \cup \partial I_{1}^{n_{0}}\right)\\
&= \sum_{K\subset \{0,1, \ldots, m\}} b_{n_{0}-q_{0}-2+|K|}\left(\bigcup_{j \in K}\pi_1\left(W_{\delta_{j},
\varepsilon_{j}}\right) \cup \pi_1\left(\partial I_{1}^{n_{0}} \times I_{1}^{h_{1}}\right)\right)\\
&= \sum_{K\subset \{0,1, \ldots, m\}} b_{n_{0}-q_{0}-2+|K|}\left(\pi_1\left(\bigcup_{j \in K}W_{\delta_{j}
\varepsilon_{j}} \cup \partial I_{1}^{n_{0}} \times I_{1}^{h_{1}}\right)\right).
\end{align*}

Observe that for every point
$\xi:=(v,y,t)\in I_1^{h_1}$, the set
$$
\left\{
x\in I_2^{n_0}\ \bigg|\
(x,v,y,t)\in
\bigcup_{j\in K}W_{\delta_j,\varepsilon_j}
\cup \partial I_1^{n_0}\times I_1^{h_1}
\right\}
$$
is of the form
$$
(U_\xi\cap I_1^{n_0})
\cup (I_2^{n_0}\setminus I_1^{n_0})= I_2^{n_0}\cap \left( U_\xi\cup (\Real^{n_0}\setminus I_1^{n_0})\right),
$$
where $U_\xi$ is open in $\Real^{n_0}$.

Indeed, for fixed $\xi=(v,y,t)$, the conditions
defining $W_{\delta_j,\varepsilon_j}$ either
cannot be satisfied or reduce to
$$
\|x-v\|^2+\varepsilon_j^2
<\delta_j^2t^{2N},
$$
which defines an open ball, possibly empty.

Since $I_1^{n_0}$ is closed in $\Real^{n_0}$,
the displayed set is open in $I_2^{n_0}$.
Then, by Lemma~\ref{le:section}, the restriction
of the coordinate projection $\pi_1$ to
$$
\bigcup_{j\in K} W_{\delta_j,\varepsilon_j} \cup \partial I_1^{n_0}\times I_1^{h_1}
$$
is locally split.

Now using Lemma~\ref{specSeqAppli} this is bounded by
\begin{align*}
 \sum_{K\subset \{0,1, \ldots, m\}}\quad \sum_{p_{1}+q_{1}=n_{0}-q_{0}-2+|K|}b_{q_{1}}\left(\bigsqcap_{1,J}^{1}
 \left(\bigcup_{j
\in K}W_{\delta_{j}, \varepsilon_{j}} \cup \partial I_{1}^{n_{0}} \times I^{h_{1}}_{1}\right)\right).
\end{align*}
\end{proof}

\subsection{Two blocks of quantifiers - $\exists\> \forall$}
In this case,
\begin{equation}\label{eq:2Q}
X = \{x_0: \exists x_1 \forall x_2 ((x_0,x_1,x_2)\in X_2)\},
\end{equation}
where $X_2 \subset \Real^{n_0+n_1+n_2}$.
Define $h_2:= n_0+n_1+ n_2+1$.
Accordingly, let $\pi_2: \Real^{n_0+n_1+h_2} \to \Real^{n_0+n_1}$,
${\rm cp}_2(X_{2})= \overline{\pi_2(\overline{X_2})}$, $\pi_{2,1}= \Real^{t_1+h_2} \to \Real^{t_1}$ and
$\pi_1: \Real^{n_0+n_1} \to \Real^{n_0}$.
In the following lemma $W_{\delta, \eps}$ relates to $X_2$ as in (\ref{eq:W}) the set $W_{\delta, \eps}$ relates to $S$.

\begin{lemma}\label{le:exists-forall}
\begin{align}\label{eq:exists-forall}
&b_{q_{0}}(X) = \displaystyle b_{q_{0}}\left(\pi_{1}\left({\rm cp}_{2}(X_{2})\right)\right) \nonumber\\
 &\leq \sum_{p_{1}+q_{1}=q_{0}}\quad \sum_{\hat{J_{1}^{1}} \subset J}\quad
 \sum_{\substack {L \subset \{ 0, 1, \ldots m \} \times \hat J_{1}^{1}\\ L \neq \emptyset}}\quad
 \sum_{p_{2} + q_{2} = t_{1} - q_{1} - |\hat{J_{1}^{1}}| + |L| - 1 }\\
 &b_{q_{2}}\left(\bigsqcap_{2}^{2}\left(\bigcup_{j \in \hat J_1^1}
 \bigsqcup_{1, \{ j \}}^{1}  \bigcup_{i \in K_{1}(j,L)}
W_{\delta_{i}, \varepsilon_{i}}  \cup B_2^2\right)\right) \nonumber,
\end{align}
where $J=\{1, \ldots, p_1+1\}$.
\end{lemma}

\begin{proof}
By Lemma~\ref{oneQuantT}:
\begin{align*}
b_{q_{0}}(X) =& \displaystyle b_{q_{0}}\left(\pi_{1}\left(\cp_{2}(X_{2})\right)\right)\\
 \leq& \sum_{p_{1}+q_{1}=q_{0}} b_{q_{1}}\left(\bigsqcap_{1, J}^{1}
 \left(T(\cp_{2}(X_{2}))\right)\right),\\
\end{align*}
and, because of Lemmas~\ref{le:rep-cp} and \ref{DeMorgan}, this is equal  to
\begin{align*}
\displaystyle \sum_{p_{1}+q_{1}=q_{0}} b_{q_{1}}\left(\bigsqcap_{1, J}^{1}\left((\cp_{2}(X_{2}))_{\delta_{0}, \varepsilon_{0}}
\cup \hdots \cup (\cp_{2}(X_{2}))_{\delta_{m}, \varepsilon_{m}} \right)\right) \\
= \sum_{p_{1}+q_{1}=q_{0}} b_{q_{1}}\left(\bigsqcap_{1, J}^{1}\left(\overline{\pi_{2}(W_{\delta_{0},
\varepsilon_{0}}) \cap \hdots \cap \pi_{2}(W_{\delta_{m}, \varepsilon_{m}})} \right)\right)\\
= \sum_{p_{1}+q_{1}=q_{0}} b_{q_{1}}\left(\overline{\bigsqcup_{1, J}^{1}\left(\pi_{2}(W_{\delta_{0},
\varepsilon_{0}}) \cap \hdots \cap \pi_{2}(W_{\delta_{m}, \varepsilon_{m}}) \right)}\right),\\
\end{align*}
which by Alexander's duality is bounded by
\begin{align*}
 &\sum_{p_{1}+q_{1}=q_{0}} b_{t_{1} - q_{1} - 1}\left(\bigsqcup_{1,J}^{1}\left(\pi_{2}(W_{\delta_{0}, \varepsilon_{0}}) \cap \hdots \cap
\pi_{2}({W_{\delta_{m}, \varepsilon_{m}}}) \right) \cup \partial I_{1}^{t_{1}}\right)\\
 &= \sum_{p_{1}+q_{1}=q_{0}} b_{t_{1} - q_{1} - 1}\left(\bigsqcup_{1, J}^{1}\left(\bigcap_{0\leq i \leq
m}\pi_{2}(W_{\delta_{i}, \varepsilon_{i}}) \right) \cup \partial I_{1}^{t_{1}}\right).\\
\end{align*}
The Mayer-Vietoris inequalities, in turn, bound this by
\begin{align}\label{eq:mv1}
\displaystyle  \sum_{p_{1}+q_{1}=q_{0}}\quad \sum_{\hat{J_{1}^{1}} \subset
J, \hat J_1^1 \neq \emptyset} b_{t_{1} - q_{1} - |\hat{J_{1}^{1}}|}\left(\bigsqcap_{1, \hat{J_{1}^{1}}}^{1}\left(
\bigcap_{0\leq i \leq m}\pi_{2}(W_{\delta_{i}, \varepsilon_{i}}) \right) \cup \partial I_{1}^{t_{1}}\right).
\end{align}

Let ${\mathcal J} := \{ 0,1, \ldots ,m \} \times \hat J_1^1$.
For each $j \in \hat J_1^1$ and each subset $L \subset {\mathcal J}$, denote
$K_1(j,L):= \{ i \in \{ 0, 1, \ldots ,m \}|\> (i,j) \in L \}$.

Again, using the Mayer-Vietoris inequalities, we have for a summand in (\ref{eq:mv1})
\begin{align*}
  &b_{t_{1} - q_{1} - |\hat{J_{1}^{1}}|}\left(\bigsqcap_{1, \hat{J_{1}^{1}}}^{1}\left(
\bigcap_{0\leq i \leq m}\pi_{2}(W_{\delta_{i}, \varepsilon_{i}}) \right) \cup \partial I_{1}^{t_{1}}\right)\\
 &\leq \sum_{L \subset {\mathcal J}, L \neq \emptyset}
 b_{t_{1} - q_{1} - |\hat{J_{1}^{1}}| + |L| - 1 } \left(\bigcup_{j \in \hat J_1^1}
 \bigsqcup_{1, \{ j \}}^{1} \left( \bigcup_{i \in K_{1}(j,L)}
\pi_{2}(W_{\delta_{i}, \varepsilon_{i}}) \right)  \cup \partial I_{1}^{t_{1}}\right)\\
&= \sum_{L \subset {\mathcal J}, L \neq \emptyset}
 b_{t_{1} - q_{1} - |\hat{J_{1}^{1}}| + |L| - 1 } \left(\bigcup_{j \in \hat J_1^1}
 \bigsqcup_{1, \{ j \}}^{1} \left( \bigcup_{i \in K_{1}(j,L)}
\pi_{2}(W_{\delta_{i}, \varepsilon_{i}}) \right)  \cup \pi_{2,1}(\partial I_{1}^{t_{1}} \times I_{1}^{h_{2}})\right)\\
&= \sum_{L \subset {\mathcal J}, L \neq \emptyset}
 b_{t_{1} - q_{1} - |\hat{J_{1}^{1}}| + |L| - 1 } \left( \pi_{2,1} \left( \bigcup_{j \in \hat J_1^1}
 \bigsqcup_{1, \{ j \}}^{1}  \bigcup_{i \in K_{1}(j,L)}
W_{\delta_{i}, \varepsilon_{i}}  \cup \partial I_{1}^{t_{1}} \times I_{1}^{h_{2}} \right) \right).
\end{align*}

Observe, that for every point $\xi:=(v,y,t) \in I_1^{h_2}$, the set
$$
\left\{ x \in I_2^{t_1}|\> (x,v,y,t) \in \bigcup_{j \in \hat J_1^1}
 \bigsqcup_{1, \{ j \}}^{1}  \bigcup_{i \in K_{1}(j,L)}
W_{\delta_{i}, \varepsilon_{i}}  \cup \partial I_{1}^{t_{1}} \times I_{1}^{h_{2}} \right\}
$$
is of the form
\begin{equation}\label{eq:open}
(U_\xi \cap I_1^{t_1}) \cup (I_2^{t_1} \setminus I_1^{t_1})=I_2^{t_1} \cap (U_\xi \cup (\Real^{t_1} \setminus I_1^{t_1})),
\end{equation}
where $U_\xi$ is open in $\Real^{t_1}$ (being defined in $I_2^{t_1}$, for a fixed $\xi$, by strict quadratic inequalities,
cf. similar argument in proof of Lemma~\ref{le:one-forall}).
Since $I_1^{t_1}$ is closed, the set (\ref{eq:open}) is open in $I_2^{t_1}$.
Then, by Lemma~\ref{le:section}, the map $\pi_{2,1}$ is locally split.

Now, by Lemma \ref{specSeqAppli}, we have
\begin{align*}
&b_{t_{1} - q_{1} - |\hat{J_{1}^{1}}| + |L| - 1 } \left( \pi_{2,1} \left( \bigcup_{j \in \hat J_1^1}
 \bigsqcup_{1, \{ j \}}^{1}  \bigcup_{i \in K_{1}(j,L)}
W_{\delta_{i}, \varepsilon_{i}}  \cup \partial I_{1}^{t_{1}} \times I_{1}^{h_{2}} \right) \right)\\
&\leq \sum_{p_{2} + q_{2} = t_{1} - q_{1} - |\hat{J_{1}^{1}}| + |L| - 1}
b_{q_{2}}\left(\bigsqcap_{2}^{2}\left(\bigcup_{j \in \hat J_1^1}
 \bigsqcup_{1, \{ j \}}^{1}  \bigcup_{i \in K_{1}(j,L)}
W_{\delta_{i}, \varepsilon_{i}}  \cup \partial I_{1}^{t_{1}} \times I_{1}^{h_{2}}\right)\right)\\
&= \sum_{p_{2} + q_{2} = t_{1} - q_{1} - |\hat{J_{1}^{1}}| + |L| - 1}
b_{q_{2}}\left(\bigsqcap_{2}^{2}\left(\bigcup_{j \in \hat J_1^1}
 \bigsqcup_{1, \{ j \}}^{1}  \bigcup_{i \in K_{1}(j,L)}
W_{\delta_{i}, \varepsilon_{i}}  \cup B_2^2\right)\right).
\end{align*}
\end{proof}

\subsection{Complexity bound for two quantifier blocks}

\begin{theorem}\label{th:two-block-complexity}
Consider set $X \subset \Real^{n_0}$ defined in (\ref{eq:2Q}).
Suppose that $n_0,n_1,n_2\geq 1$, and that $X_2$ is defined by a Boolean
combination of sign conditions involving at most $s\geq1$ Pfaffian functions,
with a common Pfaffian chain of order $\ell$ and degree $(\alpha,\beta)$.
Assume the functions are defined on a neighborhood of the compact cube,
as in the introduction. Put $M:=n_0n_1n_2$.
Then, for an absolute constant $C>0$,
\begin{equation}\label{eq:two-block-complexity}
 b(X)\leq 2^{C\ell^2 M^2}\,s^{CM^2}\,\bigl((\alpha+\beta)M\bigr)^{C\ell M^2}.
\end{equation}
\end{theorem}

\begin{proof}
Fix $0\leq q_0\leq n_0$. In the proof of Lemma~\ref{le:exists-forall}
choose $m=n_0$. Thus $p_1+q_1=q_0$ implies $p_1\leq n_0$.
Write
$$
 d:=t_1=n_0+(p_1+1)n_1,\qquad h:=h_2=n_0+n_1+n_2+1.
$$
For $\hat J_1^1\subseteq J$, and nonempty
$L\subseteq\{0,\ldots,m\}\times\hat J_1^1$, let $k=d-q_1-|\hat J_1^1|+|L|-1$.
The set $\pi_{2,1}(Z_L)$, where
$$
Z_L:= \bigcup_{j \in \hat J_1^1}
 \bigsqcup_{1, \{ j \}}^{1}  \bigcup_{i \in K_{1}(j,L)}
W_{\delta_{i}, \varepsilon_{i}}  \cup \partial I_{1}^{t_{1}} \times I_{1}^{h_{2}},
$$
in the proof of Lemma~\ref{le:exists-forall}, is open in the $d$-dimensional base cube $I_2^{t_1}$.
Consequently $b_k(\pi_{2,1}(Z_L))=0$ for $k\geq d$.
Therefore, before applying the projection $\pi_{2,1}$, we may discard all terms with $k\geq d$.
For the remaining terms we have
\[
 |L|\leq q_1+|\hat J_1^1|\leq 2n_0+1,
 \qquad 0\leq p_2\leq k\leq d-1.
\]

Since each of $n_0,n_1,n_2$ is positive, we have
\[
 d\leq n_0+(n_0+1)n_1\leq3M,\qquad h\leq4M.
\]
The $p_2$-th fibre-product summand $Y_{L,p_2} :=\bigsqcap_2^2 Z_L$
therefore has at most $D:=d+(p_2+1)h\leq15M^2$ variables.
Each of its $p_2+1\leq d\leq3M$ auxiliary fibre copies
has its own copy of the original Pfaffian chain and of the two-function Pfaffian chain $\lambda(t)=t^{-1},\> \mu(t)=t^N$,
where $d\lambda/dt=-\lambda^2,\> d\mu/dt= N\lambda \mu$.

Thus, a common Pfaffian chain for $Y_{L,p_2}$ has order $\ell'\leq(p_2+1)(\ell+2)\leq3M(\ell+2)$,
chain degree $\alpha'\leq\max\{\alpha,2\}$, and function degree
$\beta'\leq\max\{\beta,2\}$. In each fibre copy the Boolean formula
uses at most $O(s+|L|+h)$ distinct Pfaffian functions, including cube
conditions and the quadratic distance inequalities. The number of
functions in the entire fibre product is therefore
$$
 s'\leq C_1\bigl(d+(p_2+1)(s+|L|+h)\bigr)
 \leq C_2(s+1)M^2
$$
for suitable positive constants $C_1, C_2$.

For fixed positive $\delta_i,\varepsilon_i$, every point of
$W_{\delta_i,\varepsilon_i}$ satisfies $t>(\varepsilon_i/\delta_i)^{1/N}$.
Choose a number $a>0$ smaller than all these thresholds.
Replacing the boundary-cylinder auxiliary $t$-interval $[-1,1]$ by $[a,1]$ does not change the homotopy
type of $Y_{L,p_2}$ since translating the $t$-coordinate of each fibre copy to $\max\{t,a\}$ is a
strong deformation retraction.
Indeed, the non-boundary part already lies in $t>a$ and the boundary cylinder contains every auxiliary $t$-value.
The truncated set is restricted semi-Pfaffian in the domain of the Pfaffian chain (enlarged by $\lambda$ and $\mu$).
All its format bounds above are uniform in the
positive parameters and independent of the value of $N$.

Proposition~\ref{prop:pfaff} now implies
$$
 b_{q_2}(Y_{L,p_2})\leq (Ds')^{D} 2^{\ell'(\ell'-1)/2}
 \bigl(C_3(D\beta'+\min\{D,\ell'\}\alpha')\bigr)^{D+\ell'}
$$
for a constant $C_3>0$.
Note that the factor $D$ in the first parenthesis absorbs the factor $\nu\leq D$ appearing in Proposition~\ref{prop:pfaff}.

Hence
$$
 b_{q_2}(Y_{L,p_2})\leq 2^{C_4(\ell+2)^2 M^2} (s+1)^{C_4M^2}
 \bigl((\alpha+\beta+2)M\bigr)^{C_4(\ell+2)M^2}
$$
for a constant $C_4>0$.

Finally, in (\ref{eq:exists-forall}), the first spectral sequence summation has at most $n_0+1$
choices of $p_1$; the first Mayer--Vietoris summation has at most
$2^{n_0+1}$ choices of $\hat J_1^1$; the second has at most
$2^{(n_0+1)^2}$ choices of $L$; and the second spectral sequence summation has
at most $d$ choices of $p_2$ after the truncation described above.
Multiplication by these factors, and summation over $0\leq q_0\leq n_0$, is absorbed in
$$
2^{C_4(\ell+2)^2 M^2} (s+1)^{C_4M^2} \bigl((\alpha+\beta+2)M\bigr)^{C_4(\ell+2)M^2}.
$$
Increasing the absolute constant if necessary, we arrive to ~\eqref{eq:two-block-complexity}.
\end{proof}

\subsection{Two blocks of quantifiers -- $\forall\,\exists$}

The bound for a formula with prefix $\forall\,\exists$ follows from
that for a formula with prefix $\exists\,\forall$ by
Alexander's duality, Lemma~\ref{Alexander2}.

\begin{lemma}\label{le:forall-exists}
Let $n_0,n_1,n_2\geq 1$, and let
$$
Y=\left\{x_0\in I_1^{n_0}|\ \forall (x_1\in I_1^{n_1})\ \exists (x_2\in I_1^{n_2})\ \Phi(x_0,x_1,x_2)\right\},
$$
where $\Phi$ is a Boolean combination of sign conditions involving
at most $s$ Pfaffian functions with a common Pfaffian chain of order
$\ell$ and degree $(\alpha,\beta)$, defined on a neighbourhood of $I_1^{n_0+n_1+n_2}$.
Suppose that the total Betti number of every set defined by an $\exists\,\forall$ formula of format
$(n_0,n_1,n_2,s',\ell',\alpha',\beta')$ is bounded by $\mathcal B(n_0,n_1,n_2,s',\ell',\alpha',\beta')$.
Then
\begin{equation}\label{eq:forall-exists-bound}
 b(Y)\leq \mathcal B\bigl(n_0,n_1,n_2,s+n_0,\ell,\alpha, \max\{\beta,2\}\bigr)-1.
\end{equation}
In particular, the passage from $\exists\,\forall$ to $\forall\,\exists$ does not increase the Pfaffian chain order
or its degree.
\end{lemma}

\begin{proof}
Denote $X:=I_1^{n_0}\setminus Y$. 
Negating the two quantifiers gives
$$
X=\left\{x_0\in I_1^{n_0}|\ \exists x_1\in I_1^{n_1}\ \forall x_2\in I_1^{n_2}\ \neg\Phi(x_0,x_1,x_2)\right\}.
$$
Choose $\eta >1$ sufficiently close to $1$ so that the original
Pfaffian chain is defined on a neighbourhood of $I_\eta^{n_0}\times I_1^{n_1+n_2}$.
Apply Alexander's duality (Lemma~\ref{Alexander2}), with the thick boundary $I_\eta^{n_0}\setminus I_1^{n_0}$
in place of $\partial I_1^{n_0}$.
We get, for $0\leq q\leq n_0-1$,
\begin{equation}\label{eq:Alexander3}
 H_q(Y,\Real)\cong \widetilde H_{n_0-q-1}\left(X\cup(I_\eta^{n_0}\setminus I_1^{n_0}),\Real\right).
\end{equation}
Since $Y\subset I_1^{n_0}$, the set on the right is
$$
 Z_\eta:=X\cup(I_\eta^{n_0}\setminus I_1^{n_0}) =I_\eta^{n_0}\setminus Y.
$$
Both $Y$ and $Z_\eta$ are definable subsets of $\Real^{n_0}$, so their homology vanishes above degree $n_0-1$.
Moreover, $Z_\eta \neq \emptyset$, since it contains $I_\eta^{n_0}\setminus I_1^{n_0}$.
Summing over $q$ the duality isomorphisms (\ref{eq:Alexander3}) yields
\begin{equation}\label{eq:forall-exists-dual-betti}
 b(Y)=\widetilde b(Z_\eta)=b(Z_\eta)-1.
\end{equation}

Rescale the free variables in $\Real^{n_0}$ and define
$Z:=\eta^{-1}Z_\eta \subset I_1^{n_0}$.
The sets $Z$ and $Z_\eta$ are homeomorphic.
Furthermore,
$$
 Z=\left\{u_0\in I_1^{n_0}|\ \exists x_1\in I_1^{n_1}\ \forall x_2\in I_1^{n_2}\ \Psi(u_0,x_1,x_2)\right\},
$$
where
\begin{equation}\label{eq:forall-exists-Psi}
 \Psi(u_0,x_1,x_2):=
 \left(\bigvee_{r=1}^{n_0}
       \left(u_{0,r}^{2}-\eta^{-2}>0\right)\right)
 \ \lor\ \neg\Phi(\eta u_0,x_1,x_2).
\end{equation}
Indeed, the first disjunct holds precisely when $\eta u_0\notin I_1^{n_0}$, otherwise the second disjunct
expresses the negation of the original $\forall\,\exists$ condition.
The first disjunct does not depend on $x_1, x_2$, so it passes through the quantified prefix.

The Pfaffian functions appearing in $\Phi(\eta u_0,x_1,x_2)$ have a common Pfaffian chain of the same order
$\ell$ and degree $(\alpha,\beta)$.
The only additional functions in \eqref{eq:forall-exists-Psi} are the $n_0$ quadratic polynomials
$u_{0,r}^2-\eta^{-2}$.
Thus, $\Psi$ has at most $s+n_0$ defining functions, the chain order $\ell$,
and the degree $(\alpha, \max\{\beta,2\})$.
The choice of $\eta$ guarantees that these Pfaffian functions are defined on a neighbourhood of the
whole cube $I_1^{n_0+n_1+n_2}$, as required by the $\exists\,\forall$ upper bound.

Applying that bound to $Z$ and using \eqref{eq:forall-exists-dual-betti} gives
$$
 b(Y)=b(Z)-1\leq \mathcal B\bigl(n_0,n_1,n_2,s+n_0,\ell,\alpha, \max\{\beta,2\}\bigr)-1.
$$
\end{proof}

\begin{theorem}\label{th:forall-exists-complexity}
Let $Y \subset I_1^{n_0}$ be the sub-Pfaffian set defined in Lemma~\ref{le:forall-exists}.
Put $M:=n_0n_1n_2$.
Then, for an absolute constant $C>0$,
\begin{equation}\label{eq:forall-exists-complexity}
b(Y)\leq 2^{C(\ell+2)^2M^2}(s+1)^{CM^2} \bigl((\alpha+\beta+2)M\bigr)^{C(\ell+2)M^2}.
\end{equation}
\end{theorem}

\begin{proof}
According to Lemma~\ref{le:forall-exists},
$$
b(Y)\leq \mathcal B\bigl(n_0,n_1,n_2,s+n_0,\ell,\alpha, \max\{\beta,2\}\bigr).
$$
On the other hand, by Theorem~\ref{th:two-block-complexity},
$$
\mathcal B(n_0,n_1,n_2,s,\ell,\alpha,\beta) \leq b(X)\leq
2^{C\ell^2 M^2}\,s^{CM^2}\,\bigl((\alpha+\beta)M\bigr)^{C\ell M^2}.
$$
Increasing the constant $C$ if necessary, we get (\ref{eq:forall-exists-complexity}).
\end{proof}
\bigskip

\subsection*{Acknowledgements}
Construction of the approximating family for co-projection ${\rm cp}(S)$
in Section~\ref{compSec} was obtained with a substantial help from ChatGPT 6.
We thank S.S.~Podkorytov for illuminating discussion of the Alexander's duality in the definable case.
The authors take full responsibility for the mathematical content of the paper.

\end{document}